\documentclass[11pt,a4paper]{article}
\usepackage[leqno]{amsmath}
\usepackage{amssymb,amsthm}
\usepackage[hidelinks]{hyperref}

\newtheorem{theorem}{Theorem}[section]
\newtheorem{corollary}[theorem]{Corollary}
\newtheorem{lemma}[theorem]{Lemma}
\newtheorem{proposition}[theorem]{Proposition}
\newtheorem{claim}[theorem]{Claim}
\newtheorem{fact}[theorem]{Fact}
\newtheorem{definition}[theorem]{Definition}
\newtheorem{conjecture}[theorem]{Conjecture}
\numberwithin{equation}{section}
\newcommand{\A}{\mathcal A}
\newcommand{\F}{\mathcal F}
\newcommand{\G}{\mathcal G}
\newcommand{\D}{\mathcal D}

\title{The Maximum Size of an $r$-wise $t$-Intersecting Family}
\author{Peter Frankl$^1$, Jian Wang$^2$, Yaoran Yang$^3$, Yutong Zhang$^4$\\[9pt]
  \small $^1$R\'enyi Institute, Budapest, Hungary\\[3pt]
  \small $^{2,3,4}$School of Mathematics, Sichuan University, Chengdu 610065, China\\[5pt]
  \small $^1$\texttt{frankl.peter@renyi.hu}\qquad
  $^2$\texttt{wangjianmath01@scu.edu.cn}\\[2pt]
  \small $^3$\texttt{yangyaoran@stu.scu.edu.cn}\qquad
  $^4$\texttt{yutongzhang@stu.scu.edu.cn}}
\date{}
\hypersetup{
  pdftitle={The Maximum Size of an r-wise t-Intersecting Family},
  pdfauthor={Peter Frankl, Jian Wang, Yaoran Yang, Yutong Zhang}}
\begin{document}
\maketitle

\begin{abstract}
A family \(\F\subseteq 2^{[n]}\) is called \(r\)-wise \(t\)-intersecting
if any \(r\) of its members, with repetitions allowed, have at least
\(t\) vertices in common.
For \(r\ge3\) and \(1\le t\le n\), we prove that the maximum size of
such a family is
\[
  m(n,r,t)=\max_{0\le i\le (n-t)/r}|\A_i(n,r,t)|,
\]
where \(\A_i(n,r,t)=\{A\subseteq[n]\colon |A\cap[t+ri]|\ge t+(r-1)i\}\).
Up to isomorphism, the extremal families are precisely the
\(\A_i(n,r,t)\) for which the maximum is attained.
\end{abstract}

{\small\noindent\emph{Keywords.} \(r\)-wise \(t\)-intersection,
Frankl families, shifting, traces, shadows.\par}

\section{Introduction}

Let \([n]=\{1,2,\ldots,n\}\) be the standard \(n\)-element set and
more generally for positive integers \(a\le b\) set
\([a,b]=\{i\colon a\le i\le b\}\), the discrete interval. Let \(2^{[n]}\) be
the power set of \([n]\) and let $\binom{[n]}{k}$ be the family of all $k$-subsets of $[n]$.

One of the first and easiest results in extremal set theory is the
non-uniform Erd\H os--Ko--Rado Theorem.

\begin{theorem}\label{th:ekr}
Suppose that \(\F\subseteq 2^{[n]}\) satisfies \(F\cap G\ne\varnothing\)
for all \(F,G\in\F\). Then
\begin{equation}\label{eq:ekr}
  |\F|\le 2^{n-1}.
\end{equation}
\end{theorem}

For a set \(F\subseteq[n]\) let \(F^c=[n]\setminus F\) be its
\emph{complement} and \(\F^c=\{F^c\colon F\in\F\}\) be the
\emph{family of complements}.

It is immediate to see that \(F\cap G\ne\varnothing\) is equivalent to
\(F^c\cup G^c\ne[n]\) and both assumptions imply \(\F\cap\F^c=\varnothing\).
Since \(|\F|=|\F^c|\), \eqref{eq:ekr} follows from the last observation.

\begin{definition}
Let \(r,t\) be positive integers, \(r\ge2\). The family
\(\F\subseteq 2^{[n]}\) is called \emph{\(r\)-wise \(t\)-intersecting}
if for all (not necessarily distinct) \(F_1,\ldots,F_r\in\F\),
\begin{equation}\label{eq:intersection}
  |F_1\cap\cdots\cap F_r|\ge t.
\end{equation}
\end{definition}

Again, \eqref{eq:intersection} is equivalent to
\begin{equation}\label{eq:union}
  |F_1^c\cup\cdots\cup F_r^c|\le n-t.
\end{equation}

A family satisfying \eqref{eq:union} for any \(r\) members is called
\emph{\(r\)-wise \(t\)-union}. Then \(\F\subseteq 2^{[n]}\) is
\(r\)-wise \(t\)-intersecting if and only if \(\F^c\) is
\(r\)-wise \(t\)-union.

For \(n\ge t\ge1\) and any \(r\ge2\) let \(m(n,r,t)\) denote the
maximal size \(|\F|\) of an \(r\)-wise \(t\)-intersecting family \(\F\subseteq 2^{[n]}\).

The classical Katona Theorem determines the value of \(m(n,2,t)\) for
all \(n\ge t\ge1\).

\begin{theorem}[{Katona~\cite{K64}}]\label{th:katona}
Let \(1\le t\le n\) and set \(q=\lfloor(n+t)/2\rfloor\). Then
\[
  m(n,2,t)=
  \begin{cases}
    \displaystyle\sum_{i=q}^n\binom ni,
      &\text{if }n+t\text{ is even},\\[5pt]
    \displaystyle\sum_{i=q+1}^n\binom ni+\binom{n-1}{q},
      &\text{if }n+t\text{ is odd}.
  \end{cases}
\]
For \(t\ge2\), up to isomorphism, the unique extremal family consists of
all sets with at least \(q\) vertices in \([n]\) when \(n+t\) is even,
and in \([n-1]\) when \(n+t\) is odd.
\end{theorem}

Let us note that for any fixed \(t\ge1\),
\[
  \lim_{n\to\infty} \frac{m(n,2,t)}{2^n}=\frac12.
\]

For \(r\ge3\) the situation is completely different.
For example, \(m(n,3,2)=2^{n-2}\)
and \(m(n,3,t)<2^n\bigl((\sqrt5-1)/2\bigr)^t\) for all \(t\ge3\) (cf.~\cite{F76}).

The following families (often called \emph{Frankl families}) were first
defined in the doctoral thesis of the first author~\cite{FThesis}, written in 1975.

\begin{definition}\label{def:frankl-families}
Let \(n,r,t,i\) be nonnegative integers, \(n\ge t+ri\), \(r\ge2\) and $t\geq 1$. Define
\[
  \A_i(n,r,t)=\{A\subseteq[n]\colon |A\cap[t+ri]|\ge t+(r-1)i\}.
\]
\end{definition}

The condition on \(A\) can be written equivalently as
\(|[t+ri]\setminus A|\le i\), that is, \(A\) misses at most \(i\)
vertices of \([t+ri]\). Consequently \(r\) members of \(\A_i(n,r,t)\)
miss altogether at most \(ri\) vertices of \([t+ri]\). Hence
\(\A_i(n,r,t)\) is \(r\)-wise \(t\)-intersecting.

Note that with this notation the optimal families in the Katona Theorem
are \(\A_{\lfloor(n-t)/2\rfloor}(n,2,t)\), \(n\ge t\ge2\).

\begin{conjecture}[\cite{FThesis}, cf. also~\cite{CGK,F76,F76U,F79}]\label{conj:main}
For all \(r\ge3\), \(n\ge t\ge1\),
\begin{equation}\label{eq:conjecture}
  m(n,r,t)=\max_{0\le i\le(n-t)/r}|\A_i(n,r,t)|.
\end{equation}
\end{conjecture}

Simple calculation shows that, for \(n\ge t+r\),
\(\A_0(n,r,t)=\{A\subseteq[n]\colon [t]\subseteq A\}\) is maximal in
\eqref{eq:conjecture} if and only if \(t\le2^r-r-1\).
For this case \eqref{eq:conjecture} is known to be true.

\begin{theorem}[\cite{F76,F91,F19}]\label{th:small-t}
Let \(1\le t\le n\). If \(r\ge3\) and \(t\le2^r-r-1\), then
\begin{equation}\label{eq:small-t}
  m(n,r,t)=|\A_0(n,r,t)|=2^{n-t}.
\end{equation}
\end{theorem}

For \(r\ge3\), the first author proved the conjecture in the following case.

\begin{theorem}[\cite{F76U}]\label{th:fixed-n-minus-t}
Fix \(r\ge3\) and  \(d=n-t\geq 1\).
For all  \(n\geq n_0(r,d)\), with \(q=\lfloor(n-t)/r\rfloor\), we have
\[
  m(n,r,t)=|\A_q(n,r,t)|.
\]
Moreover, every extremal family is isomorphic to \(\A_q(n,r,t)\).
\end{theorem}

In~\cite{FWYZ} we proved \eqref{eq:conjecture} and determined the
extremal families for \(r\ge5\). Using random projections, Kupavskii
and Shubin~\cite{KS26} proved that for \(r\ge2\) and \(0<p\le1/2\),
some Frankl family maximizes the \(p\)-biased measure
\(\sum_{F\in\F}p^{|F|}(1-p)^{n-|F|}\) among all \(r\)-wise
\(t\)-intersecting families \(\F\subseteq 2^{[n]}\).
For \(p=1/2\), the \(p\)-biased measure of \(\F\) is \(2^{-n}|\F|\),
so \eqref{eq:conjecture} follows.

In the present paper, we give a combinatorial proof of
\eqref{eq:conjecture} for all \(r\ge3\) and determine all extremal
families.

\begin{theorem}\label{th:main}
Let \(r\ge3\) and \(n\ge t\ge1\). Then \eqref{eq:conjecture} holds.
Moreover, an \(r\)-wise \(t\)-intersecting family \(\F\subseteq 2^{[n]}\)
has size \(m(n,r,t)\) if and only if \(\F\) is isomorphic to
\(\A_i(n,r,t)\) for a maximizing \(i\).
\end{theorem}

The rest of this paper is organized as follows.
In Section~\ref{sec:prefix} we recall some results on shifting and shadows, and introduce \(s\)-ballot sets.
In Section~\ref{sec:last}, we show that if \(\F\subseteq 2^{[n]}\) is a minimal counterexample,
then \(n=t+rk\) for some \(k\ge1\) and \(\F\) contains a \((2r-3)\)-ballot set of size \(n-k\).
In Section~\ref{sec:comparison}, we use this \((2r-3)\)-ballot set in a reflection argument and apply a matching bound
to show that \(\F=\A_k(n,r,t)\), contradicting the choice of \(\F\) and proving Theorem~\ref{th:main}.

\section{Tools of the proof}\label{sec:prefix}

The most important tool for proving upper bounds concerning \(r\)-wise
\(t\)-intersecting families is shifting, an operation invented by
Erd\H os, Ko and Rado~\cite{EKR}.
For a family \(\F\subseteq 2^{[n]}\) and \(1\le i<j\le n\), one defines
\(S_{ij}(\F)\) by
\[
  S_{ij}(\F)=\{S_{ij}(F)\colon F\in\F\},
\]
where
\[
  S_{ij}(F)=
  \begin{cases}
    (F\setminus\{j\})\cup\{i\},
      &\text{if }j\in F,\ i\notin F,\ (F\setminus\{j\})\cup\{i\}\notin\F,\\
    F, &\text{otherwise}.
  \end{cases}
\]
It is important to note that \(|S_{ij}(\F)|=|\F|\) and
\(|S_{ij}(F)|=|F|\). Let us recall

\begin{lemma}[\cite{F87}]\label{lem:shifts}
Suppose that \(\F\subseteq 2^{[n]}\) is \(r\)-wise \(t\)-intersecting.
Then \textup{(i)} and \textup{(ii)} hold.
\begin{enumerate}
  \renewcommand{\labelenumi}{\textup{(\roman{enumi})}}
  \item \(S_{ij}(\F)\) is \(r\)-wise \(t\)-intersecting as well.
  \item If \(r\ge3\) and \(S_{ij}(\F)=\A_\ell(n,r,t)\) for some
  \(n,r,t,\ell\), then \(\F\) is isomorphic to \(\A_\ell(n,r,t)\) as well.
\end{enumerate}
\end{lemma}

In view of Lemma~\ref{lem:shifts}, in proving Theorem~\ref{th:main}
we can keep replacing the current \(\F\subseteq 2^{[n]}\) by \(S_{ij}(\F)\)
for all pairs \(1\le i<j\le n\).
Eventually we obtain a family \(\F\) satisfying \(S_{ij}(\F)=\F\)
for all \(1\le i<j\le n\).
Such a family is called \emph{left-shifted} or \emph{initial}.

For \(A\subseteq[n]\) and \(0\le p\le n\), let
\(d_A(p)=p-|A\cap[p]|\) be the \emph{deficit} of \(A\) on \([p]\).

\begin{lemma}[\cite{F87}]\label{lem:initial}
Suppose that \(\F\subseteq 2^{[n]}\) is \(r\)-wise \(t\)-intersecting
and initial. Then for any \(F_1,\ldots,F_r\in\F\) there exists
\(p\in[t,n]\) such that
\begin{equation}\label{eq:prefix}
  \sum_{j=1}^r d_{F_j}(p)\le p-t.
\end{equation}
\end{lemma}
In particular, for every \(F\in\F\), taking
\(F_1=\cdots=F_r=F\) in \eqref{eq:prefix}, we obtain
\[
  r d_F(p)\le p-t.
\]
Setting \(\ell=d_F(p)\), we have \(t+r\ell\le p\le n\).
Consequently \(0\le\ell\le(n-t)/r\) and
\begin{equation}\label{eq:initial}
  d_F(t+r\ell)\le\ell.
\end{equation}

Note that \eqref{eq:initial} is equivalent to \(F\in\A_\ell(n,r,t)\).
Hence Lemma~\ref{lem:initial} implies
\begin{equation}\label{eq:initial-union}
  \F\subseteq\bigcup_{0\le\ell\le(n-t)/r}\A_\ell(n,r,t)=:\A(n,r,t).
\end{equation}

Following \cite{F76}, let us give a geometric interpretation to
\eqref{eq:initial-union}.
To every subset \(A\subseteq[n]\) let us associate a walk \(W(A)\)
on lattice points of \(\mathbb Z^2\) starting from \((0,-t)\).
In the \(i\)th step, \(1\le i\le n\), we move one unit to the right
if \(i\notin A\) and one unit up if \(i\in A\).
Consider the line \(L\) defined by \(y=(r-1)x\).
The vertical distance from \((0,-t)\) to \(L\) is \(t\).
Until the walk reaches \(L\), each step to the right increases this
distance by \(r-1\) and each step upwards decreases it by \(1\).
Using this, it is easy to verify that $A\in\A(n,r,t)$ if and only if \(W(A)\) reaches (and possibly crosses) \(L\) at some point.

For every \(A\in\A(n,r,t)\), let \(\ell(A)\) denote the {\it smallest integer} \(i\)
such that \(A\in\A_i(n,r,t)\).

\begin{lemma}
For \(A\in \A(n,r,t)\) and any integer \(0\le i\le(n-t)/r\), we have
\(\ell(A)=i\) if and only if
\begin{equation}\label{eq:first}
  d_A(t+ri)=i \quad\text{and}\quad d_A(p)>(p-t)/r
  \quad\text{for }0\le p<t+ri.
\end{equation}
\end{lemma}
\begin{proof}
Suppose \(\ell(A)=i\). If \(j=d_A(p)\le(p-t)/r\) for some \(p<t+ri\),
then \(t+rj\le p\), implying \(d_A(t+rj)\le j\). Thus \(A\in\A_j(n,r,t)\) with
\(j<i\), a contradiction. Taking \(p=t+ri-1\), we obtain
\(i-1/r<d_A(p)\le d_A(t+ri)\le i\), proving \eqref{eq:first}.

Conversely, \eqref{eq:first} implies \(A\in\A_i(n,r,t)\) and
\(d_A(t+rj)>j\) for every \(0\le j<i\). Hence \(\ell(A)=i\).
\end{proof}

In the geometric interpretation, $W(A)$  starts at \((0,-t)\)
and is at \((d_A(p),p-t-d_A(p))\) after \(p\) steps.
Thus \eqref{eq:first} says that $W(A)$ first reaches \(y=(r-1)x\) at step \(t+r\ell(A)\).

Let \(I_0=\varnothing\) and \(I_i=[n-i+1,n]\) for \(1\le i\le n\).

\begin{definition}\label{def:ballot}
Let \(s\) be a positive integer. A set \(F\subseteq[n]\) is called
an \emph{\(s\)-ballot set} if for every \(1\le i\le n\),
\[
  |F\cap I_i|>s|I_i\setminus F|,
  \quad\text{or equivalently,}\quad
  (s+1)|I_i\setminus F|<i.
\]
\end{definition}

\begin{corollary}\label{cor:ballot}
Suppose that \(n=t+rk\) and \(F\subseteq[n]\) has size \(n-k\).
Then \(\ell(F)=k\) if and only if \(F\) is an \((r-1)\)-ballot set.
\end{corollary}
\begin{proof}
Since \(d_F(n)=k\), we have \(F\in\A_k(n,r,t)\).
By \eqref{eq:first} with \(p=n-i\), we have \(\ell(F)=k\) if and only if
\[
  k-|I_i\setminus F|=d_F(n-i)>\frac{n-i-t}{r}=k-\frac{i}{r}
  \quad\text{for every }1\le i\le n.
\]
Equivalently, \(r|I_i\setminus F|<i\) for every \(1\le i\le n\), as required.
\end{proof}

For \(\F\subseteq 2^{[n]}\) and \(S\subseteq T\subseteq[n]\), let
\[
  \F(S,T)=\{F\setminus T\colon F\in\F,\ F\cap T=S\}.
\]

We say that \(\D_1,\ldots,\D_r\subseteq 2^X\) are
\emph{cross \(t\)-union} on \(X\) if
\(|D_1\cup\cdots\cup D_r|\le |X|-t\) whenever \(D_i\in\D_i\)
for all \(i\in[r]\).

\begin{lemma}\label{lem:extension-bound}
Let \(\F\subseteq 2^{[n]}\) be \(r\)-wise \(t\)-intersecting and initial,
and let \(p\in[t,n]\). If \(P_1,\ldots,P_r\subseteq[p]\) satisfy
\(\left|\bigcup_i P_i\right|>p-t\), then the families
\(\F^c(P_1,[p]),\ldots,\F^c(P_r,[p])\) are
cross \(\bigl(\sum_i|P_i|+t-p\bigr)\)-union on \([p+1,n]\).
\end{lemma}
\begin{proof}
For each \(i\in[r]\), let \(E_i\in\F^c(P_i,[p])\) be arbitrary.
Applying Lemma~\ref{lem:initial} to \((P_i\cup E_i)^c\), \(i\in[r]\),
we obtain \(s\in[t,n]\) such that
\begin{equation}\label{eq:extension-prefix}
  \sum_i|P_i\cap[s]|+\sum_i|E_i\cap[s]|\le s-t.
\end{equation}
If \(s\le p\), then
\(\sum_i|P_i\cap[s]|\ge|\bigcup_i P_i|-(p-s)>s-t\), a contradiction.
Thus \(s>p\). Since \(\left|\bigcup_i E_i\right|\le
\sum_i|E_i\cap[s]|+n-s\), the assertion follows from \eqref{eq:extension-prefix}.
\end{proof}

For  \(\G \subseteq \binom{[n]}{k}\) with \(k\ge1\), its
\emph{shadow} is defined as
\[
  \partial\G=\{G\setminus\{x\}\colon G\in\G,\ x\in G\}.
\]

\begin{theorem}[\cite{FS91}]\label{th:shadow}
Let \(1\le k\le n\) and let \(1\le\ell_1<\cdots<\ell_k\le n\) be
integers. Suppose \(\G\subseteq\binom{[n]}k\) and that for every
\(G\in\G\) there is a \(j\in[k]\) such that
\(|G\cap[\ell_j]|\ge j\). Then
\[
  |\partial\G|
  \ge \min_{1\le j\le k}\frac{j}{\ell_j-j+1}\,|\G|.
\]
\end{theorem}

\begin{corollary}\label{cor:ballot-shadow}
Let \(s\ge2\) and \(k\ge1\) be integers. Suppose that
\(\varnothing\ne\G\subseteq\binom{[n-2]}k\) and
\[
  |\G|\ge s|\partial\G|.
\]
Then there exists some \(G\in\G\) such that  \(G^c=[n]\setminus G\) is an \(s\)-ballot set.
\end{corollary}
\begin{proof}
Counting pairs \((P,G)\in\partial\G\times\G\) with \(P\subseteq G\), we have
\[
  sk|\partial\G|\le k|\G|\le(n-k-1)|\partial\G|.
\]
Thus \((s+1)k\le n-1\).

Suppose that none of the sets \(G^c\) with \(G\in\G\) is an \(s\)-ballot set.
By Definition~\ref{def:ballot}, for each \(G\in\G\)
there exists \(i\in[n]\) such that $i\le(s+1)|I_i\setminus G^c|=(s+1)|G\cap I_i|$.
Let \(j=|G\cap I_i|\). Then \(1\le j\le |G|= k\), $i\leq (s+1)j$ and
\[
|G\cap(I_{(s+1)j}\setminus I_2)|=|G\cap I_{(s+1)j}|\geq |G\cap I_{i}|= j.
\]
Applying Theorem~\ref{th:shadow} to \([n-2]\) in reverse order
with \(\ell_j=(s+1)j-2\), we obtain
\[
  \frac1s<\min_{1\le j\le k}\frac{j}{sj-1}
  \le\frac{|\partial\G|}{|\G|}\le\frac1s,
\]
a contradiction.
\end{proof}

\section{Structure of a minimal counterexample}\label{sec:last}

Fix \(r\ge3\) and \(t\ge1\). Let \(\F\) be a minimal counterexample to Theorem~\ref{th:main}. That is,
\(\F\subseteq 2^{[n]}\) is an \(r\)-wise \(t\)-intersecting
family with \(|\F|=m(n,r,t)\), but \(\F\) is not isomorphic to any \(\A_i(n,r,t)\)
with \(0\le i\le(n-t)/r\). Moreover, \(n\) is the least integer for which such a family exists.
Since \(\{[t]\}=\A_0(t,r,t)\) is the unique extremal family for \(n=t\),
we have \(n>t\). By Lemma~\ref{lem:shifts}, we may assume that \(\F\)
is initial.

A family \(\D\) is called a \emph{downset} if \(E\subseteq D\in\D\) implies
\(E\in\D\). Adding subsets of members of \(\F^c\) preserves the \(r\)-wise
\(t\)-union property, so \(\F^c\) is a downset by extremality.
Since \(\F\) is initial, \(\F^c\) is right-shifted.

For \(\D\subseteq 2^{[n]}\), let
\[
  \D(n)=\{D\setminus\{n\}\colon n\in D\in\D\},\qquad
  \D(\bar n)=\{D\in\D\colon n\notin D\}.
\]

\begin{fact}\label{fact:disjoint}
If \(D_1,\ldots,D_r\in\F^c(\bar n)\) satisfy \(|\bigcup_i D_i|=n-t\),
then the \(D_i\) are pairwise disjoint and \(D_i\notin\F^c(n)\) for every \(i\).
\end{fact}
\begin{proof}
If \(D_i\in\F^c(n)\) for some $i$, say $i=1$, then $D_1\cup \{n\}\in \F^c$ and $D_1\cup \{n\},D_2,\ldots,D_r$ cover $n-t+1$ vertices, a contradiction. If $D_i\cap D_j\neq \varnothing$, say $x\in D_1\cap D_2$, then by the right-shiftedness of $\F^c$ we have $(D_1\setminus \{x\})\cup \{n\}\in \F^c$ and $(D_1\setminus \{x\})\cup \{n\},D_2,\ldots,D_r$ cover $n-t+1$ vertices, again a contradiction.
\end{proof}

Set \(q=\lfloor(n-1-t)/r\rfloor\). Then \(1\le n-t-rq\le r\).

\begin{lemma}\label{lem:divisibility}
We have \(n=t+r(q+1)\). Moreover, \(\F^c\) contains \(r\) pairwise
disjoint \((q+1)\)-subsets of \([t+rq]\).
\end{lemma}
\begin{proof}
Let
\[
  \begin{aligned}
    \D_1&=\F^c(n)\cup\{D\in\F^c(\bar n)\colon |D\cap[t+rq]|\le q\},\\
    \D_2&=\F^c(n)\cup\{D\in\F^c(\bar n)\colon |D\cap[t+rq]|>q\}.
  \end{aligned}
\]
Since $\F^c$ is a downset, we have \(\F^c(n)\subseteq\F^c(\bar n)\). Then both \(\D_1\) and \(\D_2\) are \(r\)-wise
\((t-1)\)-union on \([n-1]\) and
\[
  |\D_1|+|\D_2|=|\F^c(\bar n)|+|\F^c(n)|=|\F|.
\]

\begin{claim}\label{cl:two-families}
\(\D_1\) is \(r\)-wise \(t\)-union on \([n-1]\), whereas \(\D_2\) is not.
\end{claim}
\begin{proof}[Proof of Claim~\ref{cl:two-families}]
\renewcommand{\qedsymbol}{\(\blacksquare\)}
If \(D_1,\ldots,D_r\in\D_1\) cover \(n-t\) vertices, then by
Fact~\ref{fact:disjoint} we have \(D_i\notin\F^c(n)\) for all \(i\).
By the definition of $\D_1$, \(|D_i\cap[t+rq]|\le q\) for every \(i\), leaving at least \(t\)
vertices of \([t+rq]\) uncovered, a contradiction.

If \(\D_2\) were also \(r\)-wise \(t\)-union on \([n-1]\), then
\[
  |\F|=|\D_1|+|\D_2|\le 2m(n-1,r,t)\le m(n,r,t)=|\F|,
\]
since \(n\) may be included or omitted freely. As \(|\D_i|\le m(n-1,r,t)\)
for \(i=1,2\), equality holds for both. By the minimality of \(n\),
\(\{[n-1]\setminus D\colon D\in\D_2\}\) is isomorphic to
\(\A_j(n-1,r,t)\) for some \(0\le j\le q\). Thus for some
\(E\in\binom{[n-1]}{t+rj}\) we have
\begin{align}\label{eq-3.1}
  \D_2=\{D\subseteq[n-1]\colon |E\setminus D|\ge t+(r-1)j\}
      =\{D\subseteq[n-1]\colon |D\cap E|\le j\}.
\end{align}

If there is some \(F\in\F\) with \(|F\cap E|<t+(r-1)j\), then
\(D_1:=E\setminus F\subseteq F^c\)
 and \(|D_1|>j\).  By the downset property and \eqref{eq-3.1},
\(D_1\in\F^c(\bar n)\setminus\D_2\). By the maximality of \(\D_2\), we infer that  \(\D_2\cup\{D_1\}\) is no longer $r$-wise $t$-union on $[n-1]$. Thus there exist $D_2,\ldots,D_r\in \D_2$ such that $|D_1\cup D_2\cup \ldots\cup D_r|\geq n-t$.  Since all \(D_i\) lie in \(\F^c(\bar n)\),
we have $|D_1\cup D_2\cup \ldots\cup D_r|= n-t$. Let $D_2'=D_2\cap E$ and $D_3'=D_3\cup(D_2\setminus E)$. By \eqref{eq-3.1}, $D_2',D_3'\in \D_2$ as well and $D_2'\cup D_3'=D_2\cup D_3$. Thus $|D_1\cup D_2'\cup D_3'\cup  \ldots\cup D_r|= n-t$. However,  $|D_2'\cap [t+rq]|\leq |D_2'|\leq j\leq q$. By the definition of $\D_2$, we have  \(D_2'\in\mathcal F^c(n)\), contradicting  Fact~\ref{fact:disjoint}.
Thus \(|F\cap E|\ge t+(r-1)j\) for every \(F\in\F\). By extremality,
\(\F\) is isomorphic to \(\A_j(n,r,t)\), a contradiction.
\end{proof}

By Claim~\ref{cl:two-families}, choose \(D_1,\ldots,D_r\in\D_2\) with
\(|\bigcup_i D_i|=n-t\). By Fact~\ref{fact:disjoint}, \(D_1,\ldots,D_r\) are
pairwise disjoint and \(D_i\notin\F^c(n)\) for every \(i\). Hence
\[
  r(q+1)\le\sum_i|D_i\cap[t+rq]|\le\sum_i|D_i|=n-t\le r(q+1).
\]
Thus \(n=t+r(q+1)\) and \(D_1,\ldots,D_r\in\binom{[t+rq]}{q+1}\).
\end{proof}

For the rest of this section, we assume $n=t+rq+r$ and abbreviate \(\D(P,[t+rq])\) to
\(\D(P)\) for \(\D\subseteq 2^{[n]}\) and \(P\subseteq[t+rq]\).
Define
\[
  \G=\left\{G\in\F^c\cap\binom{[t+rq]}{q+1}\colon
  \F^c(G\setminus\{x\})=
  \binom{[t+rq+1,n]}{1}\cup\{\varnothing\}
  \text{ for all }x\in G\right\}.
\]
By the definition of \(\G\), for every \(P\in\partial\G\) we have
\begin{equation}\label{eq:shadow-extensions}
  \F^c(P)=\binom{[t+rq+1,n]}1\cup\{\varnothing\}.
\end{equation}

Let $\nu(\G)$ denote the matching number of $\G$.

\begin{fact}\label{fact:nonempty}
\(\nu(\G)\geq r\).
\end{fact}
\begin{proof}
By Lemma~\ref{lem:divisibility}, there are pairwise disjoint
\(G_1,\ldots,G_r\in\F^c\cap\binom{[t+rq]}{q+1}\).
Since $\F^c$ is right-shifted, $(G_i\setminus \{x\})\cup \{y\}\in \F^c$ for any $x\in G_i$ and any $y\in [t+rq+1,n]$. Since $\F^c$ is a downset, we have
\[
\binom{[t+rq+1,n]}1\cup\{\varnothing\}\subseteq \F^c(G_i\setminus\{x\}).
\]
For any \(x\in G_i\), by Lemma~\ref{lem:extension-bound} with \(p=t+rq\),
\(\F^c(G_1),\ldots,\F^c(G_i\setminus \{x\}),\ldots,\F^c(G_r)\) are cross
\((r-1)\)-union on \([t+rq+1,n]\).
Since \(|[t+rq+1,n]|=r\), we infer that
\[
  \F^c(G_i\setminus\{x\})=\binom{[t+rq+1,n]}1\cup\{\varnothing\}.
\]
Thus \(G_i\in\G\).
\end{proof}

For \(P\in\partial\G\), let \(d_{\G}(P)=|\{G\in\G\colon P\subseteq G\}|\).

\begin{definition}\label{def:aux}
Define \(\mathcal H_0,\ldots,\mathcal H_{2^{r-1}}\subseteq 2^{[n]}\)
as follows. For each \(P\subseteq[t+rq]\), let
\[
  \mathcal H_0(P)=
  \begin{cases}
    \{E\colon E\setminus\{n\}\in\F^c(P)\},
      & |P|>q,\ P\notin\G,\\
    \{E\colon E\cup\{n\}\in\F^c(P)\},
      & |P|\le q,\ P\notin\partial\G,\\
    \binom{[t+rq+2,n]}1\cup\{\varnothing\},
      & P\in\partial\G,\ d_{\G}(P)\le(r-1)(q+1),\\
    \F^c(P), & \text{otherwise}.
  \end{cases}
\]
For \(1\le j\le 2^{r-1}\), let
\[
  \mathcal H_j(P)=
  \begin{cases}
    2^{[t+rq+1,n]},
      & |P|>q,\ |\F^c(P)(n)|\ge j,\\
    2^{[t+rq+1,n]},
      & P\in\partial\G,\\
    2^{[t+rq+1,n]},
      & |P|\le q,\ P\notin\partial\G,\ |\F^c(P)(\bar n)|>2^{r-1}-j,\\
    \varnothing, & \text{otherwise}.
  \end{cases}
\]
\end{definition}

\begin{lemma}\label{lem:aux}
For \(0\le j\le2^{r-1}\), the family \(\mathcal H_j\) is
\(r\)-wise \(t\)-union.
\end{lemma}
\begin{proof}
Suppose for contradiction that there exist \(H_1,\ldots,H_r\in\mathcal H_j\) satisfying
\(|\bigcup_i H_i|>n-t\). Let \(P_i=H_i\cap[t+rq]\) for \(i\in[r]\).

\smallskip
\noindent\emph{Case 1. \(j\ge1\).}
Since \(|\bigcup_i P_i|>n-t-r=rq\), we may relabel so that
\(|P_i|\le q\) precisely for \(1\le i\le s\), where \(0\le s<r\).
By Definition~\ref{def:aux}, all \(\F^c(P_i)\) are nonempty and
\(|\F^c(P_r)(n)|\ge j\). By Lemma~\ref{lem:extension-bound} with
\(p=t+rq\), the families \(\F^c(P_1),\ldots,\F^c(P_r)\) are
cross \(\bigl(\sum_i|P_i|-rq\bigr)\)-union on \([t+rq+1,n]\).

For \(i\le s\), if \(A\in\F^c(P_i)(\bar n)\) and \(B\in\F^c(P_r)(n)\)
were complementary in \([t+rq+1,n-1]\), then \(A\) and \(B\cup\{n\}\)
would cover \([t+rq+1,n]\), contradicting the cross-union property
since \(\sum_i|P_i|>rq\). Thus complementation maps \(\F^c(P_r)(n)\)
injectively into \(2^{[t+rq+1,n-1]}\setminus\F^c(P_i)(\bar n)\), so
\[
  |\F^c(P_i)(\bar n)|\le 2^{r-1}-|\F^c(P_r)(n)|\le 2^{r-1}-j.
\]
Hence \(P_i\in\partial\G\) for all $i=1,2,\ldots,s$ by Definition~\ref{def:aux}.

By \eqref{eq:shadow-extensions} and the downset property, we may choose
\(E_i\in\F^c(P_i)\) with \(E_i=\{t+rq+i\}\) for \(i\le s\) and
\(E_r=\{n\}\). Since \(|P_i|=q\) for \(i\le s\)  and
\(|P_i|\ge q+1\) for \(i>s\), we have
\[
  s+1\le\left|\bigcup_i E_i\right|
  \le r-(\sum_i|P_i|-rq)\le s,
\]
a contradiction.

\smallskip
\noindent\emph{Case 2. \(j=0\).}
By Definition~\ref{def:aux}, \(H_i\setminus\{n\}\in\F^c(\bar n)\)
for every \(i\), so \(|\bigcup_i(H_i\setminus\{n\})|=n-t\).
By Fact~\ref{fact:disjoint}, the sets \(H_i\setminus\{n\}\) are pairwise
disjoint and \(H_i\cup\{n\}\notin\F^c\) for every \(i\).

Suppose \(|P_i|\le q\) for some $i$. If \(P_i\notin\partial\G\), then
by Definition~\ref{def:aux}, $(H_i\setminus P_i)\cup\{n\}\in\F^c(P_i)$, implying \(H_i\cup\{n\}\in\F^c\), a contradiction.
Thus \(P_i\in\partial\G\).
By Definition~\ref{def:aux} again and \eqref{eq:shadow-extensions},
\(H_i\setminus P_i\) is empty or a singleton. If $H_i\setminus P_i=\varnothing$ or $\{n\}$, then
\(H_i\cup\{n\}=P_i\cup\{n\}\in\F^c\)
by \eqref{eq:shadow-extensions}, a contradiction.   Thus $H_i=P_i\cup \{x\}$ with $x\in [t+rq+1,n-1]$.
In summary, we have  either $|P_i|\geq q+1$ or $H_i=P_i\cup \{x\}$ with $x\in [t+rq+1,n-1]$. Since \(n-t=r(q+1)\) and the sets \(H_i\setminus\{n\}\) are pairwise
disjoint, we infer that for each $i\in [r]$, either $|H_i\setminus \{n\}|=|P_i|= q+1$ or $H_i=P_i\cup \{x\}$ with \(P_i\in\partial\G\) and $x\in [t+rq+1,n-1]$.

Since \(|\bigcup_i H_i|>n-t\) and \(|\bigcup_i(H_i\setminus\{n\})|=n-t\), by symmetry we may assume
\[
n\in H_r \mbox{ and } P_r=H_r\setminus\{n\}\in\F^c\cap\binom{[t+rq]}{q+1}.
\]
Since \(H_r\notin\F^c\), by Definition~\ref{def:aux}
we have \(P_r\notin\G\).
As \(\F^c\) is a right-shifted downset, for every \(x\in P_r\),
\[
  \binom{[t+rq+1,n]}1\cup\{\varnothing\}
  \subseteq\F^c(P_r\setminus\{x\}).
\]
Since \(P_r\notin\G\), the inclusion is strict for some \(x\in P_r\).  By the downset property and right-shiftedness of $\F^c$, we infer that
\[
  H_r':=(P_r\setminus\{x\})\cup\{n-1,n\}\in\F^c.
\]

Recall that the sets \(H_i\setminus\{n\}\) are pairwise
disjoint. If \(H_i=P_i\cup \{t+rq+1\}\) for some $i$, then by Definition~\ref{def:aux},
\[
  d_{\G}(P_i)>(r-1)(q+1)
  \ge\left|\bigcup_{\ell\ne i}P_\ell\right|.
\]
In this case, there exists \(y\notin\bigcup_\ell P_\ell\) such that \(P_i\cup\{y\}\in\G\).  Let $H_i':=P_i\cup\{y\}\in \F^c$. If \(H_\ell=P_\ell\cup\{n-1\}\) for some \(\ell<r\),
then \(P_\ell\in\partial\G\) and
\(H_\ell':=P_\ell\cup\{t+rq+1\}\in\F^c\)
by \eqref{eq:shadow-extensions}. For all $H_\ell$ with $\ell <r$ and $H_\ell\cap \{t+rq+1,n-1\}=\varnothing$, let $H_\ell':=H_\ell \setminus \{n\}$. Now $H_1',\ldots, H_{r-1}', H_r'\in \F^c$ are pairwise disjoint and have union of size
\((r-1)(q+1)+(q+2)=n-t+1\), a contradiction.
\end{proof}

\begin{lemma}\label{lem:small-shadow}
We have
\begin{equation}\label{eq:small-shadow}
  |\G|\ge(2^r-r-2)|\partial\G|.
\end{equation}
Moreover, there exists \(P\in\partial\G\) such that
\[
  n-r-q\ge d_{\G}(P)\ge(2^r-r-1)(q+1)\ge4(r-2)(q+1).
\]
\end{lemma}
\begin{proof}
For \(G\in\G\), we have \(\F^c(G)=\{\varnothing\}\).
Otherwise \(\{n\}\in\F^c(G)\) since \(\F^c\) is a right-shifted downset.
Shifting \(x\in G\) to \(n-1\) would then yield
\(\{n-1,n\}\in\F^c(G\setminus\{x\})\), contradicting \eqref{eq:shadow-extensions}.

Fix \(P\subseteq[t+rq]\). First assume $P\notin \G\cup \partial \G$. If \(|P|\le q\), exactly
\(|\F^c(P)(\bar n)|\) indices \(1\le j\le2^{r-1}\) satisfy
\(j>2^{r-1}-|\F^c(P)(\bar n)|\), and
\(|\mathcal H_0(P)|=2|\F^c(P)(n)|\) since \(n\) may be included or omitted freely. Thus,
\[
 |\mathcal H_0(P)|+2^{1-r}\sum_{j=1}^{2^{r-1}}|\mathcal H_j(P)|-2|\F^c(P)| =2|\F^c(P)(n)| +2^{1-r} 2^r|\F^c(P)(\bar n)|-2|\F^c(P)|=0.
\]
If \(|P|>q\), exactly
\(|\F^c(P)(n)|\) indices \(j\) satisfy
\(1\le j\le|\F^c(P)(n)|\) and \(|\mathcal H_0(P)|=2|\F^c(P)(\bar n)|\). Thus,
\[
 |\mathcal H_0(P)|+2^{1-r}\sum_{j=1}^{2^{r-1}}|\mathcal H_j(P)|-2|\F^c(P)| =2|\F^c(P)(\bar n)| +2^{1-r} 2^r|\F^c(P)(n)|-2|\F^c(P)|=0.
\]

If $P\in \G$, then \(\mathcal H_0(P)=\F^c(P)=\{\varnothing\}\) and \(\mathcal H_j(P)=\varnothing\) for $j\geq 1$. Thus,
\[
 |\mathcal H_0(P)|+2^{1-r}\sum_{j=1}^{2^{r-1}}|\mathcal H_j(P)|-2|\F^c(P)| =-1.
\]
For \(P\in\partial\G\), by \eqref{eq:shadow-extensions} we have $|\F^c(P)|=r+1$ and $|\mathcal H_j(P)|=2^r$ for all $j=1,2,\ldots,2^{r-1}$. Thus,
\[
|\mathcal H_0(P)|+2^{1-r}\sum_{j=1}^{2^{r-1}}|\mathcal H_j(P)|-2|\F^c(P)|
  = |\mathcal H_0(P)|+2^r-2(r+1).
\]
 Therefore,
\[
  |\mathcal H_0(P)|+2^{1-r}\sum_{j=1}^{2^{r-1}}|\mathcal H_j(P)|-2|\F^c(P)|
  =
  \begin{cases}
    -1, & P\in\G,\\
    |\mathcal H_0(P)|+2^r-2(r+1), & P\in\partial\G,\\
    0, & \text{otherwise}.
  \end{cases}
\]

By Lemma~\ref{lem:aux} and extremality, \(|\mathcal H_j|\le|\F^c|\)
for every \(j\). Summing over all \(P\subseteq[t+rq]\), we obtain that
\[
  \begin{aligned}
    &-|\G|+\sum_{P\in\partial\G}\bigl(2^r+|\mathcal H_0(P)|-2(r+1)\bigr)\\
    &\quad=|\mathcal H_0|+2^{1-r}\sum_{j=1}^{2^{r-1}}|\mathcal H_j|-2|\F^c|
    \le (1+2^{1-r}2^{r-1}-2)|\F^c|=0.
  \end{aligned}
\]
Since each \(G\in\G\) contains exactly \(q+1\) members of \(\partial\G\),
we have \(\sum_{P\in\partial\G}d_{\G}(P)=(q+1)|\G|\). Hence
\begin{equation}\label{eq:average}
  \sum_{P\in\partial\G}\frac{d_{\G}(P)}{q+1}
  =|\G|\ge\sum_{P\in\partial\G}\bigl(2^r+|\mathcal H_0(P)|-2(r+1)\bigr).
\end{equation}
Now \eqref{eq:small-shadow} follows from \(|\mathcal H_0(P)|\ge r\).

By Fact~\ref{fact:nonempty} we have $\G\neq \varnothing$.  Then in view of  \eqref{eq:average}, there exists some \(P\in\partial\G\) such that
\[
  \frac{d_{\G}(P)}{q+1}\ge 2^r+|\mathcal H_0(P)|-2(r+1)
  \ge 2^r-r-2>r-1.
\]
Hence \(|\mathcal H_0(P)|=r+1\) by Definition~\ref{def:aux} and
\eqref{eq:shadow-extensions}. As \(\G\subseteq\binom{[n-r]}{q+1}\),
\[
  n-r-q\ge d_{\G}(P)\ge(2^r-r-1)(q+1)\ge4(r-2)(q+1).\qedhere
\]
\end{proof}

By \eqref{eq:initial-union}, \(\ell(F)\) is defined for every \(F\in\F\).
Thus, by Lemma~\ref{lem:divisibility} we define
\begin{equation}\label{eq:last-index}
  k=\max_{F\in\F}\ell(F)\le(n-t)/r=q+1.
\end{equation}

\begin{proposition}\label{prop:last}
We have \(n=t+rk\) and
\begin{equation}\label{eq:m-bound}
  n-k\ge(2^r-r-1)k+r-1\ge4(r-2)k+r-1.
\end{equation}
Moreover, \(\F\) contains a \((2r-3)\)-ballot set of size \(n-k\).
\end{proposition}
\begin{proof}
By Fact~\ref{fact:nonempty} and \eqref{eq:small-shadow}, we have
\[
  \varnothing\ne\G\subseteq\binom{[n-2]}{q+1}
  \quad\text{and}\quad
  |\G|\ge(2^r-r-2)|\partial\G|\ge(2r-3)|\partial\G|.
\]
By Corollary~\ref{cor:ballot-shadow} with \(s=2r-3\), choose a
\((2r-3)\)-ballot set \(F\in\G^c\subseteq\F\).
Since \(F\in\G^c\) and \(2r-3\ge r-1\), we have
\(|F|=n-(q+1)\) and \(F\) is also an
\((r-1)\)-ballot set.
Since \(n=t+r(q+1)\), by Corollary~\ref{cor:ballot} and \eqref{eq:last-index}
we have \(q+1=\ell(F)\le k\le q+1\).
Thus \(n=t+rk\), \(|F|=n-k\) and \eqref{eq:m-bound} follows from
Lemma~\ref{lem:small-shadow} with \(q=k-1\).
\end{proof}

\section{Comparison with \texorpdfstring{\(\A_k(n,r,t)\)} {the Frankl family}}\label{sec:comparison}

By Proposition~\ref{prop:last}, \(n=t+rk\) with \(k=q+1\ge1\), so
\(\A_k(n,r,t)=\{A\subseteq[n]\colon |A|\ge n-k\}\).
We compare the members of \(\F\) of size less than \(n-k\) with the
sets of size \(n-k\) missing from \(\F\).

\begin{lemma}\label{lem:reflection}
For every integer \(s\ge1\),
\begin{equation}\label{eq:reflection}
  \left|\F\cap\binom{[n]}{n-k-s}\right|
  \le\binom n{k-s-1}.
\end{equation}
\end{lemma}
\begin{proof}
By Proposition~\ref{prop:last}, choose a \((2r-3)\)-ballot set
\(F_\ast\in\F\) of size \(n-k\).
For any \(F\in\F\cap\binom{[n]}{n-k-s}\), apply \eqref{eq:prefix} to \(F\)
and \(r-1\) copies of \(F_\ast\). Since \(n=t+rk\), for some \(p=n-i\), we have
\[
\begin{aligned}
  0&\ge d_F(p)+(r-1)d_{F_\ast}(p)-(p-t)\\
   &=k+s-(i-|F\cap I_i|)
     +(r-1)(k-|I_i\setminus F_\ast|)-(rk-i)\\
   &=s+|F\cap I_i|-(r-1)|I_i\setminus F_\ast|.
\end{aligned}
\]
Thus \(i>0\) and by Definition~\ref{def:ballot},
\(2s+2|F\cap I_i|\le 2(r-1)|I_i\setminus F_\ast|<i\) and $i-2|F\cap I_i| >2s$.

Since \(\ell-2|F\cap I_\ell|\) starts at \(0\) and changes by \(\pm1\)
at each step, there is a smallest integer \(j:=j(F)\) with \(j-2|F\cap I_j|=2s+1\).
Set \(F'=F\triangle[n-j]\). Then
\[
  |F'|=n-j-|F\cap [n-j]|+|F\cap I_j|=n-j-|F|+2|F\cap I_j|=k+s-(2s+1)=k-s-1.
\]
Since \(F'\cap I_\ell=F\cap I_\ell\) for every \(\ell\le j\),
\(j\) is also the least integer \(\ell\) satisfying
\(\ell-2|F'\cap I_\ell|=2s+1\).
Thus \(F'\) determines \(j\) and
\(F=F'\triangle[n-j]\). Thus, $\phi(F)=F\triangle[n-j(F)]$ is an injection from $\F\cap\binom{[n]}{n-k-s}$ to $\binom{[n]}{k-s-1}$ and \eqref{eq:reflection} follows.
\end{proof}

\begin{proposition}[\cite{F87}]\label{prop:matching}
Let \(\D\subseteq\binom{[n]}k\) with \(k\ge1\), and let \(\nu\)
be its \emph{matching number}, the maximum number of pairwise disjoint
members of \(\D\).
If \(n\ge(\nu+1)k\), then
\[
  |\D|\le\nu\binom{n-1}{k-1}.
\]
\end{proposition}

\begin{lemma}\label{lem:comparison}
We have
\begin{equation}\label{eq:comparison}
  \bigl|\{F\in\F\colon |F|<n-k\}\bigr|
  \le\frac{3k}{n-2k}\left|\binom{[n]}{n-k}\setminus\F\right|.
\end{equation}
\end{lemma}
\begin{proof}
Let
\[
  \mathcal E=\left\{E\in\binom{[n]}k\colon E^c\notin\F\right\},
  \qquad \alpha(\mathcal E)=\frac{|\mathcal E|}{\binom nk}.
\]
Then \(|\mathcal E|=\left|\binom{[n]}{n-k}\setminus\F\right|\).
By Lemma~\ref{lem:reflection}, \(\F\cap\binom{[n]}{n-k-s}=\varnothing\)
for \(s\ge k\), so it suffices to consider \(1\le s<k\).

\begin{claim}\label{cl:cubic}
For \(1\le s<k\),
\begin{equation}\label{eq:secondbound}
  \left|\F\cap\binom{[n]}{n-k-s}\right|\le4s\binom n{k+s}\alpha(\mathcal E)^3.
\end{equation}
\end{claim}
\begin{proof}[Proof of Claim~\ref{cl:cubic}]
\renewcommand{\qedsymbol}{\(\blacksquare\)}
By \eqref{eq:m-bound} and \(s\le(r-2)k\), we have
\begin{align}\label{ineq-4.1}
  n-k-s\ge4(r-2)k-(s-1)\ge\left(3+\frac1s\right)(r-2)k\ge3k.
\end{align}
Choose \(E_1,E_2,E_3\) independently and uniformly from \(\binom{[n]}k\),
and then \(F\) uniformly among the \((n-k-s)\)-sets containing
\(E_1\cup E_2\cup E_3\). By symmetry, \(F\) is uniform on
\(\binom{[n]}{n-k-s}\) and, given \(F\), each \(E_j\) is uniform on \(\binom Fk\).

For \(F\in\F\cap\binom{[n]}{n-k-s}\), let \(\D_F=\binom Fk\setminus\mathcal E\).
If \(D_1,\ldots,D_{r-1}\in\D_F\) were pairwise disjoint, then
\(D_1^c,\ldots,D_{r-1}^c\in\F\) and
\[
  t\le |F\cap D_1^c\cap\cdots\cap D_{r-1}^c|=|F|-(r-1)k=t-s<t.
\]
Thus \(\nu(\D_F)\le r-2\). Since \(|F|\ge\left(3+\frac1s\right)(r-2)k\) from \eqref{ineq-4.1}, by
Proposition~\ref{prop:matching},
\[
  \Pr(E_j\notin\mathcal E\mid F)
  =\frac{|\D_F|}{\binom{|F|}k}
  \le\frac{(r-2)\binom{|F|-1}{k-1}}{\binom{|F|}k}
  =\frac{(r-2)k}{|F|}\le\frac{s}{3s+1}.
\]
Applying the union bound for each such \(F\) and averaging, we obtain
\begin{align*}
  \alpha(\mathcal E)^3
  =\Pr(E_1,E_2,E_3\in\mathcal E)
  &\ge\Pr(F\in\F,\,E_1,E_2,E_3\in\mathcal E)\\
  &\ge\left(1-\frac{3s}{3s+1}\right)\Pr(F\in\F)
  \ge\frac{\left|\F\cap\binom{[n]}{n-k-s}\right|}{4s\binom n{k+s}}.\qedhere
\end{align*}
\end{proof}

Let \(\lambda=k/(n-k)\). By \eqref{eq:m-bound}, \(\lambda<1/4\).
For \(1\le s<k\), we have
\[
  \frac{\binom n{k-s-1}}{\binom nk}
  =\prod_{i=0}^{s}\frac{k-i}{n-k+i+1}\le\lambda^{s+1},
  \qquad
  \frac{\binom n{k+s}}{\binom nk}
  =\prod_{i=1}^{s}\frac{n-k-i+1}{k+i}\le\lambda^{-s}.
\]
By \eqref{eq:reflection} and \eqref{eq:secondbound},
\begin{equation}\label{eq:two-bounds}
  \frac{\left|\F\cap\binom{[n]}{n-k-s}\right|}{\binom nk}
  \le\min\bigl\{\lambda^{s+1},\,4s\lambda^{-s}\alpha(\mathcal E)^3\bigr\}.
\end{equation}
Let \(h=\max\{s\in[k-1]\colon\lambda^s>2\alpha(\mathcal E)\}\),
with \(h=0\) if the set is empty.
By the choice of \(h\), for \(1\le s\le h\),
\[
  4s\alpha(\mathcal E)^2\le h\lambda^{2h}
  \le\frac{h}{4^{h-1}}\lambda^{h+1}\le\lambda^{h+1},
\]
and \(\lambda^{h+1}\le2\alpha(\mathcal E)\) if \(h<k-1\).
Thus by \eqref{eq:two-bounds} and \(\binom nk\alpha(\mathcal E)=|\mathcal E|\),
\begin{align*}
  \bigl|\{F\in\F\colon |F|<n-k\}\bigr|
  &=\sum_{s=1}^{k-1}\left|\F\cap\binom{[n]}{n-k-s}\right|\\
  &\le\binom nk\left(\alpha(\mathcal E)\sum_{s=1}^{h}\lambda^{-s}4 s\alpha(\mathcal E)^2
      +\sum_{s=h+1}^{k-1}\lambda^{s+1}\right)\\
  &\le\left(\sum_{s=1}^{h}\lambda^{h+1-s}
      +2\sum_{s=h+1}^{k-1}\lambda^{s-h}\right)|\mathcal E|\\
  &\le 3\sum_{s=1}^{\infty}\lambda^s|\mathcal E|
    =\frac{3\lambda}{1-\lambda}|\mathcal E|
    =\frac{3k}{n-2k}|\mathcal E|.\qedhere
\end{align*}
\end{proof}

\begin{proof}[Proof of Theorem~\ref{th:main}]
By extremality, \(|\A_k(n,r,t)\setminus\F|\le|\F\setminus\A_k(n,r,t)|\).
Since \(\binom{[n]}{n-k}\subseteq\A_k(n,r,t)\), by Lemma~\ref{lem:comparison}
we infer that
\[
  |\A_k(n,r,t)\setminus\F|\le|\F\setminus\A_k(n,r,t)|
  \le\frac{3k}{n-2k}|\A_k(n,r,t)\setminus\F|.
\]
By \eqref{eq:m-bound}, \(n-k>4k\), so \(3k/(n-2k)<1\).
Hence \(\F=\A_k(n,r,t)\), contradicting the choice of \(\F\).
Thus every extremal family is isomorphic to a Frankl family.
Since each \(\A_i(n,r,t)\) is \(r\)-wise \(t\)-intersecting, \eqref{eq:conjecture}
follows, and the extremal families are precisely the copies of the
maximizing \(\A_i(n,r,t)\).
\end{proof}

\vspace{10pt}
{\noindent \bf Acknowledgement.} The second author was supported by the
National Natural Science Foundation of China (Grant No.~12622121).

\vspace{8pt}
{\noindent \bf AI declaration.} This work was carried out with the
assistance of generative AI tools.

\end{document}